\documentclass[a4paper,11pt]{amsart}
\usepackage{amsmath,amsthm,amsfonts,amssymb,mathrsfs,mathtools}
\usepackage{enumerate}
\usepackage[colorlinks=true,linkcolor=blue,citecolor=magenta,menucolor=black]{hyperref}
\usepackage[demo]{graphicx}
\usepackage[up]{caption}
\usepackage{subcaption}
\usepackage{pgf,tikz}
\usepackage[toc,page]{appendix}
\usetikzlibrary{arrows,patterns}
\usepackage{color}
\usepackage{needspace}
\numberwithin{equation}{section}
\theoremstyle{plain}
\newtheorem{thm}{Theorem}[section]

\newtheorem{lem}[thm]{Lemma}
\newtheorem{prop}[thm]{Proposition}

\theoremstyle{definition}

\newtheorem*{defn*}{Definition}

\newtheorem{rem}[thm]{Remark}

\newtheorem{standing}[thm]{Notation}

\newcommand{\N}{\mathbb{N}}

\newcommand{\C}{\mathbb{C}}
\newcommand{\Z}{\mathbb{Z}}

\newcommand{\cD}{\mathscr{D}}

\newcommand{\cF}{\mathscr{F}}

\newcommand{\cH}{\mathscr{H}}

\newcommand{\cK}{\mathscr{K}}
\newcommand{\cL}{\mathscr{L}}

\newcommand{\cR}{\mathscr{R}}
\newcommand{\cS}{\mathscr{S}}
\newcommand{\cT}{\mathscr{T}}
\newcommand{\cU}{\mathscr{U}}
\newcommand{\cV}{\mathscr{V}}

\newcommand{\tM}{{\widetilde{M}}}

\newcommand{\Ad}{\operatorname{Ad}}

\newcommand{\id}{\operatorname{id}}

\newcommand{\op}{\operatorname{op}}

\newcommand{\rM}{\operatorname{M}}

\newcommand{\rL}{\operatorname{L}}
\newcommand{\ot}{\otimes}
\newcommand{\ovt}{\mathbin{\overline{\otimes}}}

\newcommand{\eps}{\varepsilon}

\allowdisplaybreaks

\newcommand{\car}{\curvearrowright}
\theoremstyle{plain}
\newtheorem{main}{Theorem}

\theoremstyle{definition}

\newcommand{\II}{\mathrm{II}_1}
\newcommand{\LG}{\rL(\Gamma)}

\newcommand{\fin}{\mathrm{fin}}
\newcommand{\tN}{\widetilde{N}}

\newcommand{\wc}{\mathrel{\prec_{\mathrm w}}}

\newcommand{\norm}[1]{\lVert #1\rVert_2}
\newcommand{\onorm}[1]{\lVert #1\rVert_\infty}
\newcommand{\Gfin}{\mathcal{P}_{\fin}(\Gamma)}

\hypersetup{pdftitle={W*-superrigidity for Bernoulli actions of inner amenable groups},
 pdfauthor={Daniel Drimbe}, pdfsubject={Research draft in von Neumann algebras and ergodic theory}}
\title[Inner amenability and Bernoulli actions]{\texorpdfstring{$W^*$}{W*}-superrigidity for Bernoulli actions\\ of inner amenable groups}
\author{Daniel Drimbe}
\date{}
\begin{document}

\begin{abstract}
Let $\Gamma$ be a countable non-amenable inner amenable icc group.
We prove that every non-trivial Bernoulli action of $\Gamma$ is
$W^*$-superrigid. We use spectral gap to control first the number
of Bernoulli coordinates in almost invariant vectors and then their location
at each fixed group Fourier index. %For infinite-dimensional bases we approximate the coefficients at each coordinate separately. 
We also give a deformation/rigidity proof that if $A$ is non-trivial
and amenable and $B$ is non-amenable, then $\rL(A\wr B)$ is not
isomorphic to the group von Neumann algebra of an inner amenable group.
\end{abstract}
\maketitle
\section{Introduction}
Let $\Gamma\car(X,\mu)$ be a free ergodic probability measure preserving
(pmp) action of a countable group on a standard probability space.
The action $\Gamma\car X$ is called \emph{$W^*$-superrigid} if, whenever
$\Lambda\car(Y,\nu)$ is a free ergodic pmp action of a countable group
satisfying
$\rL^\infty(X)\rtimes\Gamma\cong\rL^\infty(Y)\rtimes\Lambda$,
the two actions are conjugate. More precisely, there exist a group
isomorphism $\delta:\Gamma\to\Lambda$ and a measure space isomorphism
$\theta:X\to Y$ such that $\theta(gx)=\delta(g)\theta(x)$ for every
$g\in\Gamma$ and almost every $x\in X$.

Bernoulli actions have played a central role in the development of
Popa's deformation/rigidity theory (see the surveys
\cite{Pop06c,Vae07,Ioa12,Ioa18}).
A major breakthrough towards $W^*$-superrigidity was Popa's strong
rigidity theorem \cite{Pop06,Pop06b}. It implies that if a Bernoulli
action of an infinite conjugacy class (icc) group and a free ergodic
pmp action of an icc property (T) group give rise to isomorphic
crossed products, then the actions are conjugate. A natural question
was whether one could impose all the rigidity assumptions on one
of the two actions, leaving the other action arbitrary.

The first existence result for virtually $W^*$-superrigid actions
was obtained by Peterson \cite{Pet10}. Shortly thereafter, Popa and
Vaes \cite{PV10} discovered the first explicit families of
$W^*$-superrigid actions. Since then, $W^*$-superrigidity has been
established for a wide variety of actions (see, e.g.,
\cite{FV10,CP10,HPV10,Va10b,CS11,CSU11,PV11,PV12,Bou13,CIK13,
CK15,Dr15,GITD16,Dr18,DV21,HH22}).

In the case of Bernoulli actions, Ioana \cite{Ioa11} proved that
every Bernoulli action of an icc group admitting an infinite normal
subgroup with relative property (T) is $W^*$-superrigid.
Subsequently, by exploiting Popa's spectral gap rigidity
\cite{Pop08}, Ioana, Popa and Vaes \cite[Theorem~10.1]{IPV13}
established the same conclusion for non-amenable icc groups which
are products of two infinite groups and, more generally, for groups
admitting a suitable chain of subgroups. Building on their argument,
Horbez, Huang and Ioana \cite[Corollary~8.5]{HHI23} proved
$W^*$-superrigidity for Bernoulli actions of one-ended icc Artin
groups.

The goal of this paper is to establish $W^*$-superrigidity for
Bernoulli actions of icc non-amenable inner amenable groups.
Recall that $\Gamma$ is \emph{inner amenable} if there exists a
conjugation-invariant mean on $\Gamma$ which vanishes on finite sets.

Ioana and Tucker-Drob proved that the Bernoulli actions of non-amenable inner
amenable groups are $\cU_{\fin}$-cocycle superrigid
\cite[Theorem~11 and Corollary~12]{TD20}. For icc groups this implies
orbit equivalence superrigidity. Whether these Bernoulli actions
are $W^*$-superrigid remained open. Our main result settles this
question.

\begin{main}\label{main:A}
Let $\Gamma$ be a countable non-amenable inner amenable icc group.
Then for every non-trivial standard probability space $(X_0,\mu_0)$
the Bernoulli action $\Gamma\car (X_0,\mu_0)^\Gamma$ is
$W^*$-superrigid.
\end{main}

Effros \cite{Ef75} proved that if
$\Gamma$ is icc and $\LG$ has property Gamma, then $\Gamma$ is
inner amenable. The converse fails even for non-amenable icc groups,
as shown by Vaes \cite{Vae12}.

The special case of Theorem~\ref{main:A} in which $\LG$ has property
Gamma follows from known results. Indeed, by \cite[Theorem~3.1]{HU},
there exists a decreasing sequence of diffuse
abelian subalgebras $A_n\subset\LG$ such that
$\LG=\bigvee_{n\ge1}(A_n'\cap\LG)$.
Thus one can exhaust $\LG$ by increasing subalgebras, each commuting
with a diffuse algebra. This allows one to apply Popa's spectral gap
argument to the comultiplication as in \cite[Corollary~4.3]{IPV13}
and then pass to the increasing
union by \cite[Corollary~3.7]{dSHHS}. This gives $W^*$-superrigidity of the
Bernoulli action (see Remark~\ref{rem:gamma}).

For an inner amenable group whose factor fails to have property Gamma,
such an exhaustion is impossible. The difficulty is to recover the
rigidity of the comultiplication from almost invariance under
conjugation alone, in the absence of these diffuse relative commutants.
We explain how to overcome this difficulty in the outline of the
proof of Theorem~\ref{main:A} below.

Our second application concerns the extent to which inner amenability
can be detected from the group von Neumann algebra. We write
$A\wr B=(\bigoplus_B A)\rtimes B$ for the regular wreath product,
where $B$ acts by left translation.

\begin{main}\label{main:B}
Let $A$ and $B$ be countable groups with $A$ non-trivial and amenable
and $B$ non-amenable. If $\Lambda$ is a countable group such that
$\rL(A\wr B)\cong\rL(\Lambda)$, then $\Lambda$ is not inner amenable.
\end{main}

Theorem~\ref{main:B} is known, even without the amenability assumption
on $A$. Indeed, Ding and Kunnawalkam Elayavalli
\cite[Theorem~1.7]{DKE21} proved that $A\wr B$ is properly proximal
whenever $A$ is non-trivial and $B$ is non-amenable. By Ding,
Kunnawalkam Elayavalli and Peterson \cite[Theorem~6.4]{DKEP22},
a group is properly proximal if and only if its group von Neumann
algebra is properly proximal. Thus $\Lambda$ is properly proximal
and hence is not inner amenable by Boutonnet, Ioana and Peterson
\cite[Proposition~4.11]{BIP18}. In Section~\ref{sec:wreath} we give
a direct deformation/rigidity proof for amenable $A$.

\subsection*{Outline of the proof of Theorem~\ref{main:A}}
The main novelty of our proof is a second application of Popa's
spectral gap argument, using asymptotically bimodular isometries
in place of an $s$-malleable deformation. The first application of
spectral gap controls the number of Bernoulli coordinates occurring
in a sequence of almost invariant vectors. However, even a single
Bernoulli coordinate may escape to infinity while the group Fourier
index remains fixed. To rule this out, we introduce isometries into
a doubled Bernoulli crossed product and apply spectral gap a second time.

Let $\Gamma\car(X,\mu)=(X_0,\mu_0)^\Gamma$ be as in
Theorem~\ref{main:A} and put $A_0=\rL^\infty(X_0)$ and
$A=\rL^\infty(X)=\ovt_{i\in\Gamma}A_0$.
Suppose that a countable group $\Lambda$ admits a free ergodic pmp
action $\Lambda\car(Y,\nu)$ such that, writing $B=\rL^\infty(Y)$,
we have $M=A\rtimes\Gamma=B\rtimes\Lambda$.
By orbit equivalence superrigidity \cite{TD20}, it suffices to show
that $A$ and $B$ are unitarily conjugate in $M$.

Denote by $(u_g)_{g\in\Gamma}$ and $(v_s)_{s\in\Lambda}$ the
canonical unitaries of the two crossed products. Put $N=M\ovt M$
and let $\Delta:M\to N$ be the comultiplication given by
$\Delta(bv_s)=bv_s\ot v_s$ for $b\in B$ and $s\in\Lambda$.
Following Ioana \cite{Ioa11} (see also
\cite[proof of Theorem~10.1]{IPV13}), we reduce the problem
to finding $w\in\cU(N)$ such that
\begin{equation}\label{eq:outline-localization}
 w\Delta(\LG)w^*\subset\LG\ovt\LG.
\end{equation}

By inner amenability, choose probabilities $\mu_n$ on $\Gamma$ escaping
finite sets and asymptotically invariant under conjugation. Put
\[
 \widehat\xi_n=\sum_{k\in\Gamma}\sqrt{\mu_n(k)}\,\Delta(u_k)\ot u_k,
 \qquad \widehat\pi(g)=\Ad(\Delta(u_g)\ot u_g).
\]
Then $\|\widehat\pi(g)\widehat\xi_n-\widehat\xi_n\|_2\to0$ for every
$g\in\Gamma$. Fix $P\in\{M\ot1,1\ot M\}$ and write $N=P\ovt M$
with $P$ first. On the second factor we use the free product version
of Popa's $s$-malleable deformation \cite{Pop06} introduced by
Ioana \cite{Ioa07}. Denote this deformation by $\alpha_t$ and put
$\widehat\alpha_t=\alpha_t\ot\id$.

\smallskip
\noindent\textbf{Step 1.} Popa's spectral gap argument, as in
\cite[Claim~5.11]{TD20} and \cite[Section~8.1, Claim~1]{Dr23}, gives
(Proposition~\ref{prop:length})
\begin{equation}\label{eq:outline-length}
 \lim_{t\to0}\sup_n\|\widehat\alpha_t(\widehat\xi_n)-\widehat\xi_n\|_2=0.
\end{equation}
\noindent\textbf{Step 2.} We prove in Lemma~\ref{lem:decay7} that
\begin{equation}\label{eq:outline-decay}
 \lim_n\|(E_{P\ovt A}\ot\id)(x\widehat\xi_n y)\|_2=0
 \qquad(x,y\in N).
\end{equation}
By relative mixing, \eqref{eq:outline-length} and \eqref{eq:outline-decay}
give uniform convergence of $\alpha_t$ on $\Delta(\LG)_1$
(Proposition~\ref{prop:transfer}). Applying \cite[Theorem~4.2]{IPV13}
in both factors gives \eqref{eq:outline-localization} (Lemma~\ref{lem:local}).

\smallskip
\noindent\textbf{Proof of Step 2.} Throughout this sketch we assume
that $\dim A_0<\infty$. (For a general base, the second
spectral gap argument localizes the Bernoulli coordinates at each
fixed Fourier index (Theorem~\ref{thm:uniformVr}). To conclude the
proof, we also need the finite-dimensional approximation provided
by Lemma~\ref{lem:internal}.)

Let $e_h$ denote the projection onto the $h$-th Fourier summand in
the second factor. Fix a free ultrafilter $\omega$ on $\N$.
For a bounded operator $T$, denote by $T^\omega$ its componentwise
extension to the Hilbert space ultrapower. Put
\[
 \widehat\xi=(\widehat\xi_n)_\omega,\qquad
 \eta=\sum_{h\in\Gamma}e_h^\omega\widehat\xi,\qquad
 \|\eta\|_2^2=\sum_{h\in\Gamma}\lim_{n\to\omega}
                         \|e_h\widehat\xi_n\|_2^2.
\]

Fix a proper integer-valued length $\ell$ on $\Gamma$ and put
$B_r=\{i:\ell(i)\le r\}$. In $N_2=P\ovt((A\ovt A)\rtimes\Gamma)$
with the diagonal action, the isometry $V_r$ moves precisely the
coordinates outside $B_r$ to the second copy of $A$.
To prove Step~2, it suffices to establish the following three claims.

\smallskip
\noindent\textbf{Claim 1 (Orthogonality).} \emph{For every $r\geq1$,
$V_r^\omega\eta$ is orthogonal to the original space, i.e.,
$(E_N\ot\id)^\omega V_r^\omega\eta=0$.}

Since $A_{B_r}=\ovt_{i\in B_r}A_0$ is finite dimensional, Claim~1
follows from the decay estimate of Lemma~\ref{lem:slices}
(see Section~\ref{subsec:baseapprox}, equation~\eqref{eq:finiteorth}).

\smallskip
\noindent\textbf{Claim 2 (Asymptotic invariance).} \emph{For every
$g\in\Gamma$, we have}
\[
 \lim_{r\to\infty}\|\widehat\pi^\omega(g)V_r^\omega\eta
       -V_r^\omega\eta\|_2=0.
\]
By Lemma~\ref{lem:normal}, $\widehat\pi^\omega(g)\eta=\eta$ for every
$g\in\Gamma$. The key observation is that the Bernoulli length estimate
from Step~1, together with the tracial identities of
Lemma~\ref{lem:reiter}(ii), implies that the isometries $V_r^\omega$
are asymptotically bimodular on $\eta$ (Lemma~\ref{lem:bimod}).
This yields Claim~2.

\smallskip
\noindent\textbf{Claim 3 (Vanishing).} $\eta=0$.

\smallskip
\noindent\emph{Proof of Claim~3.} We can now apply spectral gap a second time. By
Lemmas~\ref{lem:coarse} and~\ref{lem:gap}, there exist a finite
set $K\subset\Gamma$ and $C>0$ such that
\[
 \|\xi-(E_N\ot\id)^\omega\xi\|_2^2
 \leq C\sum_{g\in K}\|\widehat\pi^\omega(g)\xi-\xi\|_2^2
 \qquad\big(\xi\in(L^2(N_2)\ot\ell^2(\Gamma))^\omega\big).
\]
Taking $\xi=V_r^\omega\eta$ and using Claim~1 and the fact that
$V_r^\omega$ is an isometry, we obtain
\[
 \|\eta\|_2^2=\|V_r^\omega\eta\|_2^2
 \leq C\sum_{g\in K}
 \|\widehat\pi^\omega(g)V_r^\omega\eta-V_r^\omega\eta\|_2^2.
\]
Since $K$ is finite, Claim~2 implies that the right-hand side tends
to zero as $r\to\infty$. Hence $\eta=0$.\hfill$\square$

By Claim~3, $\lim_{n\to\omega}\|e_h\widehat\xi_n\|_2=\|e_h^\omega\eta\|_2=0$ for every
$h\in\Gamma$. As $\omega$ was arbitrary, $\|e_h\widehat\xi_n\|_2\to0$.
This implies Step~2.

\subsection*{Comments}
The first version of this manuscript was written before Yafei Zhao
posted the preprint \cite{Zha26} on arXiv. In that work, Zhao proves
Popa's conjecture on uniqueness of the Cartan subalgebra, up to unitary
conjugacy, for Bernoulli crossed products of non-amenable groups.
Combined with the orbit equivalence superrigidity of the actions in
Theorem~\ref{main:A}, this gives another proof of Theorem~\ref{main:A}.

\subsection*{Acknowledgments}
D.D. was partially supported by the Simons Foundation and NSF grant DMS~\#2452525.

\subsection*{Use of artificial intelligence}
On November 30, 2026, the author obtained the initial proof of
Theorem~\ref{main:A} with the assistance of OpenAI's ChatGPT, having
suggested adapting the argument of \cite[Section~8.1]{Dr23} to the
present setting. The main difficulty in pursuing this approach was
to overcome the obstruction to applying relative mixing. In this
direction, ChatGPT supplied the key idea of constructing the splitting
isometries $V_r$ from a proper length function on $\Gamma$ and
exploiting the Bernoulli length estimate from Step~1 to establish
their asymptotic bimodularity on the vector $\eta$
(Lemma~\ref{lem:bimod}).

In subsequent exchanges, the author used ChatGPT to develop and refine
the arguments. 
 The author takes responsibility for the mathematical content and
the final presentation.
\section{Preliminaries}\label{sec:prelim}

All tracial von Neumann algebras $(M,\tau)$ have separable predual
and faithful normal tracial state. We write $L^2(M)$ for the completion
of $M$ in the norm $\|x\|_2=\tau(x^*x)^{1/2}$, $M_1$ for its operator
norm unit ball and $\cU(M)$ for its unitary group. For a unital
subalgebra $P\subset M$, we denote by $E_P$ both the trace-preserving
conditional expectation onto $P$ and its extension to $L^2(M)$.
We denote by $P'\cap M$ the \emph{relative commutant} of $P$ in $M$
and by $\mathcal N_M(P)=\{u\in\cU(M):uPu^*=P\}$ its \emph{normalizer}.
We say that $P$ is \emph{regular} in $M$ if $\mathcal N_M(P)''=M$.
A maximal abelian regular von Neumann subalgebra is called a
\emph{Cartan subalgebra}.

\subsection{Intertwining-by-bimodules}
We use the following form of Popa's intertwining criterion
\cite[Theorem~2.1 and Corollary~2.3]{Pop06}.

\begin{thm}[Popa]\label{corner}
Let $(M,\tau)$ be a tracial von Neumann algebra, $p,q\in M$
nonzero projections and $P\subset pMp$, $Q\subset qMq$ unital
von Neumann subalgebras. Let $\mathcal G\subset\cU(P)$ be a
subgroup generating $P$. The following conditions are equivalent.
\begin{enumerate}[\rm (i)]
\item There exist projections $p_0\in P$, $q_0\in Q$, a normal
$*$-homomorphism $\theta:p_0Pp_0\to q_0Qq_0$ and a nonzero partial
isometry $v\in q_0Mp_0$ such that $\theta(x)v=vx$ for every
$x\in p_0Pp_0$.
\item There is no sequence $(u_n)_n\subset\mathcal G$ such that
$\|E_Q(xu_ny)\|_2\to0$ for all $x,y\in M$.
\end{enumerate}
\end{thm}

If the equivalent conditions
of Theorem~\ref{corner} hold, we write $P\prec_M Q$ and say that
\emph{a corner of $P$ embeds into $Q$ inside $M$}.

\subsection{Weak containment of bimodules}
Let $M$ and $N$ be tracial von Neumann algebras. An $M$-$N$
\emph{bimodule} (or \emph{correspondence}) $ {}_M\cH_N$ is a Hilbert
space $\cH$ endowed with a unital $*$-homomorphism
$\pi_{\cH}\colon M\odot N^{\op}\to\mathbb B(\cH)$ whose restrictions
to $M$ and $N^{\op}$ are normal. Here $N^{\op}$ denotes the opposite
algebra of $N$ and $\odot$ denotes the algebraic tensor product.
We write $x\xi y=\pi_{\cH}(x\ot y^{\op})\xi$ for $x\in M$,
$y\in N$ and $\xi\in\cH$.

Given two $M$-$N$ bimodules $\cH$ and $\cK$, we say that $\cH$ is
\emph{weakly contained} in $\cK$, and write $\cH\wc\cK$, if
\[
 \|\pi_{\cH}(z)\|\leq\|\pi_{\cK}(z)\|
 \qquad\text{for all }z\in M\odot N^{\op}.
\]
The trivial $M$-$M$ bimodule is $L^2(M)$ with left and right
multiplication. The coarse $M$-$N$ bimodule is $L^2(M)\ot L^2(N)$
with $x(\xi\ot\eta)y=x\xi\ot\eta y$.

We denote by $\ot_R$ the relative tensor product of bimodules over
$R$. Relative tensor products preserve weak containment
\cite[Section~2]{IPV13}.

\subsection{Bernoulli supports and Fourier indices}
Let $\Gamma$ be a countably infinite group and let $(A_0,\tau_0)$
be a non-trivial tracial von Neumann algebra. Put
\[
 A=A_0^{\ovt\Gamma},\qquad M=A\rtimes\Gamma,\qquad
 N=P\ovt M,\qquad R=P\ovt A ,
\]
where $P$ is a tracial von Neumann algebra, possibly $\C$. We use the
product trace and denote by $\sigma$ the Bernoulli shift. In expressions
involving $N$ write $u_h$ for $1\ot u_h$. For a finite subset $J$ of
$\Gamma$ let
\[
 \cH_J^A=\bigotimes_{i\in J}\big(L^2(A_0)\ominus\C1\big)
           \ \subset L^2(A),
\]
with the vector $1$ at every other coordinate and $\cH_\varnothing^A=\C1$.
Writing $\Gfin$ for the family of finite subsets, we have
\begin{equation}\label{eq:grading}
 L^2(N)=\bigoplus_{h\in\Gamma}\ \bigoplus_{J\in\Gfin}
              \big(L^2(P)\ot\cH_J^A\big)u_h .
\end{equation}
This follows by expanding the orthogonal decomposition
$L^2(A_0)=\C1\oplus(L^2(A_0)\ominus\C1)$ in each coordinate.

For $d\ge0$ and $F\in\Gfin$ let $q_{>d}$ and $e_F$ be the projections
onto the summands in \eqref{eq:grading} satisfying $|J|>d$ and $h\in F$,
respectively. Put $q_{\le d}=1-q_{>d}$ and $e_h=e_{\{h\}}$. Thus
\[
 e_F(x)=\sum_{h\in F}E_R(xu_h^*)u_h,\qquad e_{\{e\}}=E_R.
\]
These two families commute. For example, if $a_i,a_j$ are centered
at distinct coordinates $i,j$, the vector $a_i a_j u_h$ is fixed by
$q_{>1}$ for every $h$, while $e_F$ fixes it exactly when $h\in F$
and otherwise kills it. We amplify all these projections by the
identity on any auxiliary Hilbert space.

\subsection{Bernoulli extensions and the deformation}
Let $A_0\subset B_0$ be a unital trace-preserving inclusion, set
$M_{B_0}=B_0^{\ovt\Gamma}\rtimes\Gamma$.
For $J\in\Gfin$ denote by $\cD_J$ the subspace of $L^2(B_0^{\ovt\Gamma})$
with factors $L^2(B_0)\ominus L^2(A_0)$ on $J$ and $L^2(A_0)$
elsewhere. It is an $A$-bimodule and $\sigma_s(\cD_J)=\cD_{sJ}$.

We recall the standard weak containment argument for Bernoulli
extensions. For $B_0=A_0\ovt A_0$ it appears in the proof of
\cite[Lemma~5.1]{Pop08}. For $B_0=A_0*\rL(\Z)$ see
\cite[proof of Theorem~3.1, Claim~1]{Dr18}. We give the common
argument for an arbitrary tracial inclusion $A_0\subset B_0$.

We use the lemma for $A_0\subset A_0*\rL(\Z)$ in the proof of
Proposition~\ref{prop:length}, for $A_0\subset A_0\ovt A_0$ in
Section~\ref{subsec:coordinates}, and for $D_0\subset D_0\ovt D_0$
in the proof of Lemma~\ref{lem:internal}.

\begin{lem}\label{lem:coarse}
Assume that $A_0$ is amenable. Then
\[
 L^2(M_{B_0})\ominus L^2(M)\wc L^2(M)\ot L^2(M)
\]
as $M$-correspondences. After tensoring the inclusion by $P$, the
corresponding complement is weakly contained in
$L^2(N)\ot_P L^2(N)$, where $P$ denotes $P\ot1$.
\end{lem}

\begin{proof}
Fix a nonempty finite $J\subset\Gamma$ and let
$K=\{g\in\Gamma:gJ=J\}$. This group is finite since $k\mapsto kj$
embeds $K$ into $J$ for any fixed $j\in J$. Put
\[
 S=A\rtimes K,\qquad \cV_J=\bigoplus_{k\in K}\cD_Ju_k.
\]
Then $\cV_J$ is an $S$-bimodule. Indeed, $\cD_J$ is an $A$-bimodule
and for $a,b\in A$, $k,l,m\in K$ and $\xi\in\cD_J$,
\[
 (au_l)(\xi u_k)(bu_m)=a\sigma_l(\xi)\sigma_{lk}(b)u_{lkm}
 \in\cV_J,
\]
since $\sigma_l(\cD_J)=\cD_{lJ}=\cD_J$.

Writing $\Gamma J=\{sJ:s\in\Gamma\}$, we claim that multiplication
gives an isomorphism of $M$-bimodules
\[
 L^2(M)\ot_S\cV_J\ot_S L^2(M)
 \longrightarrow\bigoplus_{I\in\Gamma J,\ h\in\Gamma}\cD_Iu_h,
 \qquad x\ot\xi\ot y\mapsto x\xi y
\]
for $x,y\in M$ and $\xi\in\cV_J$. Choose sets $\cS,\cT$ of
representatives for $\Gamma/K$ and $K\backslash\Gamma$, respectively.
As right and left $S$-modules, respectively, we have
\[
 L^2(M)=\bigoplus_{s\in\cS}u_sL^2(S),\qquad
 L^2(M)=\bigoplus_{t\in\cT}L^2(S)u_t.
\]
Thus the domain is the orthogonal sum of copies of $\cV_J$ indexed
by $(s,t)\in\cS\times\cT$, via $\xi\mapsto u_s\ot\xi\ot u_t$.
Multiplication maps each copy isometrically onto
\[
 u_s\cV_Ju_t=\bigoplus_{h\in sKt}\cD_{sJ}u_h,
 \qquad u_s(\xi u_k)u_t=\sigma_s(\xi)u_{skt}.
\]
Distinct $s\in\cS$ give distinct supports $sJ$. For each fixed $s$,
the sets $sKt$, $t\in\cT$, partition $\Gamma$. Hence these images
are orthogonal and exhaust the target, proving the claim.

Since $A$ is amenable and $K$ is finite, $S=A\rtimes K$ is amenable.
Thus every $S$-$S$ bimodule, in particular $\cV_J$, is weakly
contained in the coarse $S$-bimodule (see \cite{AD}). Inducing
to $M$ and summing over orbit representatives gives the first
assertion. Tensoring with the identity $P$-bimodule gives the second.
\end{proof}

Following \cite[proof of Proposition~2.3]{Ioa07}, take
$B_0=A_0*\rL(\Z)$ with its free product trace and write
$\tM=B_0^{\ovt\Gamma}\rtimes\Gamma$ and $\tN=P\ovt\tM$.
Let $z=\exp(ib)$ be the canonical Haar unitary of $\rL(\Z)$ with
$b$ the principal argument, and put $z_t=\exp(itb)$. The free
Bernoulli deformation $\alpha_t$ acts by $\Ad z_t$ at each coordinate and
fixes $P$ and all $u_h$. We record the estimates we use
(cf.\ \cite[Section~4]{IPV13}).

\begin{lem}\label{lem:multiplier}
Let $\rho_t=|\tau(z_t)|^2$. The map $E_N\alpha_t$ acts by
$\rho_t^{|J|}$ on the $(J,h)$-summand in \eqref{eq:grading}. For every
integer $d\ge0$ and every $\xi\in L^2(N)$, we have
\begin{equation}\label{eq:trans}
 2(1-\rho_t^{d+1})\|q_{>d}\xi\|^2
 \le \|\alpha_t(\xi)-\xi\|^2
 \le 2\|(1-E_N)\alpha_t(\xi)\|^2 .
\end{equation}
Both inequalities persist after Hilbert space amplification.
\end{lem}

\begin{proof}
Freeness gives $E_{A_0}(z_taz_t^*)=\rho_t a$ if $\tau_0(a)=0$.
Taking tensor products proves the multiplier formula. On length $j$
the middle squared norm has multiplier $2(1-\rho_t^j)$, whereas the
last squared norm before the factor $2$ has multiplier $1-\rho_t^{2j}$.
For $j>d$ we have $1-\rho_t^j\ge1-\rho_t^{d+1}$, while
$1-\rho_t^j\le1-\rho_t^{2j}$ for every $j\ge0$. Summing over
the orthogonal decomposition gives \eqref{eq:trans}.
\end{proof}

\subsection{Inner amenability}
Let $\Gamma$ be a countable inner amenable group.
Then there exist finitely supported probabilities $\mu_n$ on $\Gamma$ such that
\begin{equation}\label{eq:prob}
 \|g\mu_ng^{-1}-\mu_n\|_1\longrightarrow0\quad(g\in \Gamma),
 \qquad \mu_n(F)\longrightarrow0\quad(F\subset \Gamma\text{ finite}).
\end{equation}
See \cite[Lemma~5.3]{TD20} for details.

\section{The first spectral gap argument}\label{sec:gap}

\begin{standing}\label{not:bernoulli}
Let $\Gamma\car(X_0,\mu_0)^\Gamma$ be as in Theorem~\ref{main:A}.
Put $A_0=L^\infty(X_0,\mu_0)$ and $A=A_0^{\ovt\Gamma}$. Suppose
that $M=A\rtimes\Gamma=B\rtimes\Lambda$, where $B=L^\infty(Y,\nu)$
and $\Lambda\car(Y,\nu)$ is a free ergodic pmp action.
Denote the canonical unitaries by $u_g$ and $v_s$, respectively.
Consider the comultiplication associated with the second decomposition
\[
 \Delta:M\to N=M\ovt M,\qquad \Delta(bv_s)=bv_s\ot v_s.
\]
For $P=M\ot1$ or $1\ot M$, write
$N=P\ovt M$, flipping the factors when necessary. We denote by
$\alpha_t$ the Bernoulli deformation in the last factor and by
$\widehat\alpha_t$ its amplification by $\id_{\ell^2(\Gamma)}$.

Put $\widehat N=N\ovt\LG$ and $\widehat u_g=\Delta(u_g)\ot u_g$.
Consider the unitary representations $\pi$ on $L^2(N)$ and
$\widehat\pi$ on $L^2(\widehat N)$ given by
\[
 \pi(g)\xi=\Delta(u_g)\xi\Delta(u_g)^*,\qquad
 \widehat\pi(g)\eta=\widehat u_g\eta\widehat u_g^*.
\]
Identifying $u_k\in L^2(\LG)$ with $\delta_k\in\ell^2(\Gamma)$,
we have $\widehat\pi(g)=\pi(g)\ot\rho_g$, where
$\rho_g\delta_k=\delta_{gkg^{-1}}$. We identify $N$ with $N\ot1$
and write $\rho_g$ also for $1\ot\rho_g$.
We also put $L=\LG$ and $Q=\Delta(L)$.
\end{standing}

\subsection{Almost invariant vectors}
\begin{lem}\label{lem:reiter}
For any sequence $(\mu_n)_n$ as in \eqref{eq:prob}, the unit vectors
\begin{equation}\label{eq:label}
 \widehat\xi_n=\sum_{k\in\Gamma}\sqrt{\mu_n(k)}\,\widehat u_k
 \in L^2(\widehat N)
\end{equation}
satisfy
\begin{enumerate}[\rm (i)]
\item $\lim_n\|\widehat\pi(g)\widehat\xi_n-\widehat\xi_n\|_2=0$
for every $g\in\Gamma$,
\item $\|x\widehat\xi_n\|_2=\|\widehat\xi_n x\|_2=\|x\|_2$
for every $x\in N$ and every $n$.
\end{enumerate}
\end{lem}

\begin{proof}
Since $\widehat\pi(g)\widehat u_k=\widehat u_{gkg^{-1}}$,
we have $\|\widehat\pi(g)\widehat\xi_n-\widehat\xi_n\|_2^2
\leq\|g\mu_ng^{-1}-\mu_n\|_1$, which gives (i) by \eqref{eq:prob}.
Part (ii) follows from orthogonality of the $u_k$ in the last
tensor factor and unitarity of the $\Delta(u_k)$.
\end{proof}

\subsection{Spectral gap for the comultiplication}
For an $N$-bimodule $\cH$ we use the analogous representations
on $\cH$ and $\cH\ot\ell^2(\Gamma)$,
\[
 \pi_{\cH}(g)\xi=\Delta(u_g)\xi\Delta(u_g)^*,\qquad
 \widehat\pi_{\cH}(g)=\pi_{\cH}(g)\ot\rho_g.
\]
We omit subscripts when the bimodule is clear. We use the following
estimate for the free Bernoulli extension and for both doubled
algebras in Section~\ref{sec:transfer}.

\begin{lem}\label{lem:gap}
Let $P\in\{M\ot1,1\ot M\}$. Then there exist a finite set $K\subset\Gamma$
and $C>0$ such that for every $N$-correspondence
$\cH\wc L^2(N)\ot_P L^2(N)$ and every $\xi\in\cH\ot\ell^2(\Gamma)$,
\begin{equation}\label{eq:gap}
 \|\xi\|^2\le C\sum_{g\in K}\|\widehat\pi_{\cH}(g)\xi-\xi\|^2.
\end{equation}

\end{lem}

\begin{proof}
Regard $L^2(N)$ as an $M$-$P$ correspondence with left action
through $\Delta$. We check that it is weakly contained in the coarse
$M$-$P$ correspondence, following the computation in
\cite[Lemma~10.2(5)]{IPV13}.

For $P=1\ot M$ the unitary
$bv_s\ot\xi\mapsto bv_s\ot v_s^*\xi$ carries the left action to
the usual action of $M$ on the first factor and preserves right
multiplication on the second. For $P=M\ot1$, left multiplication by
$v_s$ on the second $L^2(M)$ is a multiple of $\lambda_\Lambda$,
as seen by writing $L^2(M)=\bigoplus_s v_s L^2(B)$. On removing
the multiplicity we obtain the correspondence
\[
 L^2(M)\ot_B L^2(M)\longrightarrow L^2(M)\ot\ell^2(\Lambda),
 \qquad bv_s\ot_B y\longmapsto bv_s y\ot\delta_s .
\]
This is unitary since the $B$-valued inner products of $bv_s$ and
$b'v_t$ vanish for $s\ne t$, and for $s=t$ agree with
$v_s^*b^*b'v_s$. It intertwines the indicated actions. Amenability
of $B$ gives the claim.

Fuse on the right over $P$ with $L^2(N)$ and restrict the right
action to $\Delta(M)$. We obtain weak containment in an amplification
of the coarse $M$-correspondence. Restricting both actions to $\LG$
gives a multiple of the coarse $\LG$-correspondence. On
$\ell^2(\Gamma)\ot\ell^2(\Gamma)$ the diagonal action is
$(s,t)\mapsto(gs,tg^{-1})$. All orbits are free, so this
representation is a multiple of $\lambda_\Gamma$.

Consequently, the conjugation representation through $\Delta(u_g)$
on $L^2(N)\ot_P L^2(N)$ is weakly contained in $\lambda_\Gamma$.
Restrict the correspondence representations to the unitaries
$\Delta(u_g)\ot(\Delta(u_g)^*)^{\op}$. Weak containment and Fell absorption give
$\widehat\pi_{\cH}\wc\lambda_\Gamma\ot\rho\cong
\lambda_\Gamma^{\oplus\dim\ell^2(\Gamma)}$.
Non-amenability gives a spectral gap inequality for $\lambda_\Gamma$,
hence the same inequality for every weakly contained representation.

\end{proof}

\subsection{Uniform convergence on the almost invariant vectors}
\begin{prop}\label{prop:length}
Let $P\in\{M\ot1,1\ot M\}$ and let $\alpha_t$ be the Bernoulli deformation
on the tensor factor complementary to $P$, acting trivially on $P$.
For any sequence
$(\mu_n)_n$ satisfying \eqref{eq:prob}, the vectors \eqref{eq:label}
satisfy
\begin{align}
 \lim_{t\to0}\sup_n\|\widehat\alpha_t(\widehat{\xi}_n)-\widehat{\xi}_n\|^2
 =\lim_{t\to0}\sup_n
    \sum_{k\in \Gamma}\mu_n(k)\norm{\alpha_t(\Delta(u_k))-\Delta(u_k)}^2&=0,
       \label{eq:avg}\\
 \lim_{d\to\infty}\sup_n\|q_{>d}\widehat{\xi}_n\|&=0.
       \label{eq:tight}
\end{align}
\end{prop}

\begin{proof}
We follow the spectral gap argument of Ioana and Tucker-Drob
\cite[proof of Theorem~11, Claim~5.11]{TD20} and
\cite[Section~8.1, Claim~1]{Dr23}.

Put $\tN=P\ovt\tM$ and $\zeta_{n,t}=\widehat\alpha_t(\widehat\xi_n)$. For $x\in\tN$,
orthogonality of the $u_k$ in the last tensor factor gives
\[
 \|x\zeta_{n,t}\|_2^2
 =\sum_k\mu_n(k)\|x\alpha_t(\Delta(u_k))\|_2^2
 =\|x\|_2^2=\|\zeta_{n,t}x\|_2^2.
\]
Writing $\widehat u_g=(\widehat u_g-\widehat\alpha_t(\widehat u_g))
+\widehat\alpha_t(\widehat u_g)$ in $[\widehat u_g,\zeta_{n,t}]$
and using these identities, we get
\begin{align*}
 \|\widehat\pi(g)\zeta_{n,t}-\zeta_{n,t}\|_2
 &\le 2\|\alpha_t(\Delta(u_g))-\Delta(u_g)\|_2\\
 &\quad+\|\widehat\pi(g)\widehat\xi_n-\widehat\xi_n\|_2.
\end{align*}

We now apply Lemma~\ref{lem:gap}. By Lemma~\ref{lem:coarse}, we have
\[
 \cH:=L^2(\tN)\ominus L^2(N)\wc L^2(N)\ot_P L^2(N).
\]
Put $\eta_{n,t}=((1-E_N)\ot\id)\zeta_{n,t}\in\cH\ot\ell^2(\Gamma)$.
Since $\Delta(u_g)\in N$, the projection $(1-E_N)\ot\id$ commutes
with $\widehat\pi(g)$. Thus Lemma~\ref{lem:gap} gives a finite set
$K\subset\Gamma$ and $C>0$, independent of $n$ and $t$, such that
\begin{align*}
 \|\eta_{n,t}\|_2^2
 &\le C\sum_{g\in K}\|\widehat\pi(g)\eta_{n,t}-\eta_{n,t}\|_2^2\\
 &\le C\sum_{g\in K}\|\widehat\pi(g)\zeta_{n,t}-\zeta_{n,t}\|_2^2.
\end{align*}
Combining this with the commutator estimate above and
Lemma~\ref{lem:reiter}(i), we obtain
\[
 \limsup_n\|\eta_{n,t}\|_2^2
 \le 4C\sum_{g\in K}\norm{\alpha_t(\Delta(u_g))-\Delta(u_g)}^2.
\]
The right hand side tends to zero with $t$. Apply the upper bound in
\eqref{eq:trans} to get
$\lim_{t\to0}\limsup_n\|\widehat\alpha_t(\widehat{\xi}_n)-\widehat{\xi}_n\|=0$.

The lower bound in \eqref{eq:trans}, first choosing $t\ne0$ small
and then $d$ large so that $\rho_t^{d+1}<1/2$, gives
$\lim_d\limsup_n\|q_{>d}\widehat\xi_n\|=0$. Increasing $d$ handles
the finitely many remaining vectors. The multiplier formula on lengths
at most $d$ now gives uniform convergence. Orthogonality
of the labels gives the equality in \eqref{eq:avg}.
\end{proof}

\section{Decay of the coefficients of the comultiplication}
\label{sec:delta}
We use Notation~\ref{not:bernoulli}. We show that
$\Delta(u_k)$ tends to zero relative to each tensor factor as
$k\to\infty$ in $\Gamma$. We first establish decay relative to
the Cartan subalgebra $B$. Both $A$ and $B$ are diffuse since
they are Cartan subalgebras of a $\II$ factor.

\begin{lem}\label{lem:mixing}
For all $x,y\in M$ we have $\norm{E_B(xu_k y)}\to0$ as
$k\to\infty$ in $\Gamma$, i.e., as $k$ leaves every finite subset.
\end{lem}

\begin{proof}
Write $L=\LG$. First $B\nprec_M L$. This is the diffuse regular
subalgebra argument of \cite[Theorem~3.1]{Pop06}, as used in
\cite[proof of Theorem~10.1, Step~1]{IPV13}. For clarity, $L\subset M$
is mixing. Indeed, for centered $a,b\in A$ and a weakly null sequence
of unitaries $w_n=\sum_h c_{n,h}u_h$ of $L$, one has
\[
 \norm{E_L(a w_n b)}^2
   =\sum_h|c_{n,h}|^2|\tau(a\sigma_h(b))|^2\longrightarrow0
\]
by mixing of the shift. Including group translates and approximating
gives mixing on $M\ominus L$. If $B\prec_M L$, diffuseness and
\cite[Proposition~3.4(2)]{Dr18} give a non-zero partial isometry
$v\in M$ with $v^*Mv\subset L$, since $B$ is regular.
Then $p=v^*v\in L$ and $pMp=pLp$. As $L$ is a factor, finitely many
partial isometries of $L$ with initial projections below $p$ and
orthogonal ranges summing to $1$ give $M=L$, a contradiction.

We also have, for $a,b\in M$,
\begin{equation}\label{eq:correlations}
 \tau(u_k^*a u_k b)-\tau(u_k^*E_L(a)u_k E_L(b))\longrightarrow0.
\end{equation}
For $a=a_0u_s$ and $b=b_0u_t$ both traces vanish unless
$k^{-1}sk=t^{-1}$. On these indices the difference is
$\tau(\sigma_{k^{-1}}(a_0)\sigma_{t^{-1}}(b_0))-\tau(a_0)\tau(b_0)$.
Mixing and $L^2$-approximation prove \eqref{eq:correlations}.

Fix $m\ge1$ and $\eps>0$. By $B\nprec_M L$ choose successively
$b_1,\ldots,b_m\in\cU(B)$ satisfying
$\norm{E_L(x^*b_i^*b_jx)}<\eps$ for $i\ne j$.
Abelianness of $B$ gives
\[
 \norm{E_B(xu_k y)}
 \le \left\|m^{-1}\sum_{i=1}^m b_i x u_k y b_i^*\right\|_2.
\]
Square and apply \eqref{eq:correlations} to each off-diagonal term
with $a=x^*b_i^*b_jx$ and $b=y b_j^*b_i y^*$. The limsup of the
square is at most
$m^{-1}\onorm{x}^2\onorm{y}^2+\eps\onorm{y}^2$.
Letting $\eps\to0$ and $m\to\infty$ proves the assertion.
\end{proof}

\begin{lem}\label{lem:slices}
For $P=M\ot1$ or $1\ot M$ and all $x,y\in N$ we have
\[
 \lim_{k\to\infty}\|E_P(x\Delta(u_k)y)\|_2=0.
\]
\end{lem}

\begin{proof}
In the original ordering put $\tau_z(a)=\tau(z^*a)$. Write
$u_k=\sum_s b_s(k)v_s$ in $B\rtimes\Lambda$.
For $z=bv_t$, $b\in B$, the two slices are
\[
 (\tau_z\ot\id)(\Delta(u_k))=\tau(z^*u_k)v_t,\qquad
 (\id\ot\tau_z)(\Delta(u_k))=\tau(z^*v_t)b_t(k)v_t.
\]
The first tends to zero by orthogonality of the $u_k$ and the second
by Lemma~\ref{lem:mixing} applied to $b_t(k)=E_B(u_kv_t^*)$.
Both slice norms are bounded by $\norm{z}$ since $\norm{\Delta(u_k)}=1$.
Thus the slice estimates extend to all $z\in L^2(M)$ by density.
For elementary tensors $x,y$ the expectation onto $P$ is a slice
multiplied on the left and right by fixed operators. The general
case follows by bounded $L^2$-approximation and unitarity of $\Delta(u_k)$.
\end{proof}

\section{A second spectral gap argument}\label{sec:split}

We use Notation~\ref{not:bernoulli}. Fix $P\in\{M\ot1,1\ot M\}$
and write $N=P\ovt(A\rtimes\Gamma)$ with $P$ first.
By Proposition~\ref{prop:length}, we have
\[
 \lim_{d\to\infty}\sup_n\|q_{>d}\widehat\xi_n\|_2=0.
\]
This estimate alone controls the number of Bernoulli coordinates
involved in $\widehat\xi_n$, but gives no information on their location.
Indeed, fix $h\in\Gamma$ and $a\in A_0\ominus\C1$ with $\|a\|_2=1$.
Denoting by $a_i$ the copy of $a$ at coordinate $i$, we have
\[
 q_{>1}(a_i u_h)=0\qquad(i\in\Gamma),
\]
although the Bernoulli supports $\{i\}$ escape every finite subset
of $\Gamma$ as $i\to\infty$.

For $\widehat\xi_n$ we also
have $\|\widehat\pi(g)\widehat\xi_n-\widehat\xi_n\|_2\to0$ for every $g\in\Gamma$. Our key observation is that we can use the almost
invariance of $\widehat\xi_n$ a second time to rule out this phenomenon
on every fixed finite set of Fourier indices. To this end, we introduce
a family of isometries into a doubled Bernoulli crossed product.
In Lemma~\ref{lem:bimod} we use the length estimate of
Proposition~\ref{prop:length} to establish asymptotic bimodularity
on the part supported on fixed Fourier indices. This allows us to
apply spectral gap a second time in Theorem~\ref{thm:uniformVr}.

\subsection{The splitting isometries}\label{subsec:splitting}
Choose a proper symmetric integer-valued length $\ell$ on $\Gamma$.
For instance, enumerate the unordered pairs $\{s,s^{-1}\}$ of
non-identity elements, assign the $j$th pair cost $j$, and minimize
the total cost of a word representing a given group element. Give
the identity length zero. There are only finitely many words of
bounded cost, reversing a word preserves its cost, and concatenation
gives the triangle inequality. Thus the balls $B_r=\{i:\ell(i)\le r\}$
are finite and
\begin{equation}\label{eq:lengthineq}
 |\ell(si)-\ell(i)|\le\ell(s)\qquad(s,i\in\Gamma).
\end{equation}

For $I\subset\Gamma$ put $A_I=\ovt_{i\in I}A_0$, viewed as a
subalgebra of $A$ by inserting units outside $I$. Throughout this
section we work with the original base $A_0$. Put
\[
 R=P\ovt A,\qquad
 N_2=P\ovt\big((A\ovt A)\rtimes\Gamma\big),
\]
where the action is diagonal. The inclusion $N\subset N_2$ uses
the first copy of $A$ and preserves the group unitaries.

\smallskip
\noindent\textbf{Notation.}
Put $\cL=\ell^2(\Gamma)$ and
\[
 \cK=L^2(N)\ot\cL\ \subset\ \cK_2=L^2(N_2)\ot\cL.
\]
We use the same notation for an operator $T$ and its amplification
$T\ot\id_{\cL}$. For finite $F\subset\Gamma$ and $r\ge1$, let
$e_F$ and $Q_r$ be the orthogonal projections on $\cK$ with ranges
\[
 e_F\cK=\bigoplus_{h\in F}L^2(R)u_h\ot\cL,\qquad
 Q_r\cK=\bigoplus_{h\in\Gamma}L^2(P\ovt A_{B_r})u_h\ot\cL.
\]
Thus $e_F$ restricts the group Fourier indices to $F$, whereas $Q_r$
restricts the Bernoulli coordinates to $B_r$ in each Fourier coefficient.
In particular, $e_FQ_r=Q_re_F$. We write $e_h=e_{\{h\}}$.

\smallskip
\noindent\textbf{Construction of the isometries.}
The decomposition $A=A_{B_r}\ovt A_{\Gamma\setminus B_r}$
gives a trace-preserving homomorphism $\iota_r:A\to A\ovt A$ by
\[
 \iota_r(ab)=a\ot b,\qquad
 a\in A_{B_r},\quad b\in A_{\Gamma\setminus B_r}.
\]
Thus, for $a\in A_0$,
\[
 \iota_r(a_i)=
 \begin{cases}
 a_i\ot1 &\text{if }i\in B_r,\\
 1\ot a_i &\text{if }i\notin B_r.
 \end{cases}
\]
Put $\theta_r=\id_P\ot\iota_r$. Since $\theta_r$ preserves the trace
and distinct Fourier summands are orthogonal, the formula
\[
 V_r(fu_h)=\theta_r(f)u_h\qquad(f\in R,\ h\in\Gamma)
\]
defines an isometry $V_r:L^2(N)\to L^2(N_2)$. In the preceding example,
suppressing $P$, we have
\[
 V_r(a_i u_h)=
 \begin{cases}
 (a_i\ot1)u_h &\text{if }i\in B_r,\\
 (1\ot a_i)u_h &\text{if }i\notin B_r.
 \end{cases}
\]
In the second case $V_r(a_i u_h)$ is orthogonal to $L^2(N)$ since
$\tau(a)=0$. In both cases the Fourier index $h$ is unchanged.

We still denote by $V_r$ the isometry from $\cK$ to $\cK_2$ given by
\begin{equation}\label{eq:split}
 V_r(fu_h\ot v)=\theta_r(f)u_h\ot v
       \qquad(f\in R,\ h\in\Gamma,\ v\in\cL).
\end{equation}

\begin{lem}[Transversality]\label{lem:transversalityVr}
For every $r\geq 1$ and every $\xi\in\cK$, we have
\begin{equation}\label{eq:transversalityVr}
 \|V_r\xi-\xi\|_2^2
 =2\|V_r\xi-(E_{N}\ot\id)(V_r\xi)\|_2^2=2\|(1-Q_r)\xi\|_2^2.
\end{equation}
\end{lem}

\begin{proof}
By the definition of $V_r$, we have
\begin{equation}\label{eq:compressionVr}
 (E_{N}\ot\id)V_r=Q_r.
\end{equation}
Indeed, for every $a\in A_{B_r}$, $b\in A_{\Gamma\setminus B_r}$
and $h\in\Gamma$, we have
\[
 E_{N}(V_r(ab u_h))
 =E_{N}((a\ot b)u_h)
 =a\tau(b)u_h.
\]
Since $V_r$ is an isometry, we obtain
\begin{align*}
 \|V_r\xi-\xi\|_2^2
 &=2\|\xi\|_2^2-2\mathrm{Re}\langle V_r\xi,\xi\rangle\\
 &=2\|\xi\|_2^2-2\|Q_r\xi\|_2^2\\
 &=2\|V_r\xi-(E_{N}\ot\id)(V_r\xi)\|_2^2=2\|(1-Q_r)\xi\|_2^2.
\end{align*}
This proves the lemma.
\end{proof}

Thus the displacement of $\xi$ measures exactly the contribution of
Bernoulli supports meeting $\Gamma\setminus B_r$.

The difficulty is that $\iota_r$ need not commute with the shift.
To control the resulting error in left and right multiplication, we
first restrict to fixed Fourier indices and then use the length estimate
of Proposition~\ref{prop:length} in Lemma~\ref{lem:bimod}.

\subsection{The part supported on fixed Fourier indices}

Let $(\widehat\xi_n)_n$ be the vectors in \eqref{eq:label}.
As in Notation~\ref{not:bernoulli}, we use
$\widehat\pi(g)=\Ad(\Delta(u_g))\ot\rho_g$ on both $\cK$ and $\cK_2$.

Fix a free ultrafilter $\omega$ on $\N$. We use the Hilbert space
ultrapower $\cK^\omega$, i.e., bounded sequences modulo those whose
norms tend to zero along $\omega$. For a bounded operator $T$ we write
$T^\omega$ for its componentwise extension to the corresponding
Hilbert space ultrapowers. We usually omit the superscript for
$e_F,Q_r,q_{>d}$ and $V_r$.

Put $\widehat\xi=(\widehat\xi_n)_\omega$. By Lemma~\ref{lem:reiter}
and Proposition~\ref{prop:length},
\begin{equation}\label{eq:fixed-vector-inputs}
 \widehat\pi(g)\widehat\xi=\widehat\xi\quad(g\in\Gamma),
 \qquad \lim_{d\to\infty}\|q_{>d}\widehat\xi\|_2=0.
\end{equation}
To retain the part of a vector supported on fixed Fourier indices,
put
\[
 p=\bigvee_{h\in\Gamma}e_h^\omega,\qquad
 p\xi=\sum_{h\in\Gamma}e_h^\omega\xi
 \quad(\xi\in\cK^\omega),
\]
where the sum converges in norm. The join is taken after passing to
the ultrapower, so $p$ can be strictly smaller than $1$. For instance,
if $h_n\to\infty$ in $\Gamma$ and $v\in\cL$ is a unit vector, then
$p(u_{h_n}\ot v)_\omega=0$.

Although $Q_r\to1$ strongly on $\cK$, the projections $Q_r^\omega$
need not converge strongly to $1$ even on $p\cK^\omega$. Indeed,
take $a_i$ as at the beginning of this section, $i_n\to\infty$ in
$\Gamma$ and a unit vector $v\in\cL$. Then the unit vector
$\zeta=(a_{i_n}u_e\ot v)_\omega$ satisfies
\[
 p\zeta=\zeta,\qquad q_{>1}\zeta=0,\qquad
 Q_r^\omega\zeta=0\quad\text{for every }r\ge1.
\]
Thus a fixed Fourier index and Bernoulli length one still allow
the Bernoulli support to escape.

For $\eta=p\widehat\xi$, our goal is to prove that
\[
 \lim_{r\to\infty}\|V_r^\omega\eta-\eta\|_2=0
 ,\qquad
 \lim_{r\to\infty}\|(1-Q_r^\omega)\eta\|_2=0.
\]
These two assertions are equivalent by Lemma~\ref{lem:transversalityVr}.
We first show that $\eta$ inherits the invariance of $\widehat\xi$.
The length estimate then gives asymptotic bimodularity on $\eta$,
allowing us to apply spectral gap a second time.

\begin{lem}\label{lem:normal}
Let $\xi\in\cK^\omega$ and put $\eta=p\xi$. Assume that for some
$C>0$ we have
\begin{equation}\label{eq:vectorbound}
 \|x\xi\|_2,\ \|\xi x\|_2\leq C\|x\|_2\qquad(x\in N).
\end{equation}
Then, for every $x\in N$,
\[
 p(x\xi)=x\eta,\qquad p(\xi x)=\eta x.
\]
In particular, if $\widehat\pi(g)\xi=\xi$ for every $g\in\Gamma$,
then $\widehat\pi(g)\eta=\eta$ for every $g\in\Gamma$.
\end{lem}

\begin{proof}
Put $\eta_h=e_h^\omega\xi$ for $h\in\Gamma$. We first show that
\begin{equation}\label{eq:marginal}
 \|x\eta_h\|_2,\ \|\eta_h x\|_2\leq C\|x\|_2\qquad(x\in N).
\end{equation}
Indeed, compressing left multiplication by $x^*x$ to $L^2(R)u_h$
gives left multiplication by $E_R(x^*x)$, since only the identity
Fourier coefficient preserves the index $h$. Thus, putting
$a=E_R(x^*x)^{1/2}$ and using that $a$ commutes with $e_h$ as a
left multiplier, we get
\[
 \|x\eta_h\|_2^2=\|a\eta_h\|_2^2
 \leq\|a\xi\|_2^2\leq C^2\|a\|_2^2=C^2\|x\|_2^2.
\]
The right-hand estimate follows similarly using $E_R(xx^*)$.
For finite $F\subset\Gamma$, summing over $h\in F$ gives
\begin{equation}\label{eq:bound}
 \|x\eta\|_2,\ \|\eta x\|_2
 \leq C|F|\|x\|_2+\|x\|_\infty\|\eta-e_F^\omega\eta\|_2.
\end{equation}

For finite Fourier sums $x$, both identities follow since multiplication
on either side by elements of $R$ preserves each Fourier summand and
multiplication by group unitaries permutes them. For general $x$,
choose uniformly bounded finite Fourier sums $x_j$ converging to $x$
in $L^2$. By \eqref{eq:vectorbound}, $x_j\xi\to x\xi$ and
$\xi x_j\to\xi x$ in norm. On $\eta$, apply \eqref{eq:bound} to
$x-x_j$ and let first $j\to\infty$ and then $F\nearrow\Gamma$.
This proves both identities.

Finally, if $\widehat\pi(g)\xi=\xi$, then
$\Delta(u_g)\rho_g(\xi)=\xi\Delta(u_g)$. Since $\rho_g$ commutes
with $p$ and both $N$-actions, applying $p$ gives
$\Delta(u_g)\rho_g(\eta)=\eta\Delta(u_g)$.
\end{proof}

\subsection{A criterion for asymptotic bimodularity}
We isolate the properties of a vector that allow us to split its
Bernoulli coordinates compatibly with left and right multiplication.
The following lemma requires no invariance assumption. It applies
to the splitting maps of Section~\ref{subsec:splitting} for any tracial
algebras $P,A_0$ and any countable group $\Gamma$.

\begin{lem}\label{lem:bimod}
Let $\xi\in\cK^\omega$ and put
$\eta=p\xi=\sum_{h\in\Gamma}e_h^\omega\xi$. Assume that
\begin{enumerate}[\rm (i)]
\item there exists $C>0$ such that
$\|x\xi\|_2,\ \|\xi x\|_2\leq C\|x\|_2$ for every $x\in N$,
\item $\lim_{d\to\infty}\|q_{>d}\xi\|_2=0$.
\end{enumerate}
Then, for every $x\in N$,
\begin{equation}\label{eq:bimod}
 \lim_{r\to\infty}\big(
 \|V_r(x\eta)-xV_r\eta\|_2+\|V_r(\eta x)-(V_r\eta)x\|_2\big)=0.
\end{equation}
\end{lem}

\begin{proof}
By scaling $\xi$ we may assume that $C=1$. Since $p$ commutes with
$q_{>d}$, (ii) gives
\[
 \|q_{>d}\eta\|_2=\|p q_{>d}\xi\|_2
 \leq\|q_{>d}\xi\|_2\longrightarrow0.
\]

\smallskip
\noindent\emph{Step 1. Group unitaries.} Fix $s\in\Gamma$.
On a tensor with support $J$, the maps $V_ru_s$ and $u_sV_r$
agree unless $J$ meets $B_r\triangle s^{-1}B_r$.
Each $i\in J$ belongs to this symmetric difference for at most
$|\ell(si)-\ell(i)|\leq\ell(s)$ radii. Thus
\begin{equation}\label{eq:annuli}
 \sum_{r\geq1}\|(V_ru_s-u_sV_r)q_{\leq d}\eta\|_2^2
 \leq 4d\ell(s)\|\eta\|_2^2.
\end{equation}
Indeed, for each $r$ the difference has norm at most $2$ and vanishes
off the indicated support summands. Summing the squared norms of the
projections onto these summands counts each support of size at most
$d$ at most $d\ell(s)$ times. This proves the estimate on $\cK$.
Passing first to the ultrapower for finite sums over $r$ and then
taking their supremum gives \eqref{eq:annuli}.

For fixed $d$ the summand tends to zero as $r\to\infty$. Thus (ii) gives
\[
 \limsup_{r\to\infty}\|V_r(u_s\eta)-u_sV_r\eta\|_2
 \leq 2\|q_{>d}\eta\|_2\xrightarrow[d\to\infty]{}0.
\]
On the right, $V_r(\zeta u_s)=(V_r\zeta)u_s$ for every $\zeta$ by
\eqref{eq:split}.

\smallskip
\noindent\emph{Step 2. Local coefficients.}
For $h\in\Gamma$ and finite $F\subset\Gamma$, put
$\eta_h=e_h^\omega\xi$ and $\eta_F=e_F^\omega\eta=\sum_{h\in F}\eta_h$.
By definition of $p$, $\eta_F\to\eta$ in norm as $F\nearrow\Gamma$.
The maps $V_r$ are $P$-bimodular.
For $a\in A_{B_m}$ the left action is intertwined on the entire space
for $r\ge m$. On the right, $(fu_h)a=f\sigma_h(a)u_h$. Given a
finite $F$, all $\sigma_h(a)$, $h\in F$, lie in $A_{B_r}$ for large $r$.
Hence the right action is intertwined exactly on $\eta_F$. Replacing
$\eta_F$ by $\eta$ costs at most $2\onorm{a}\|\eta-\eta_F\|$,
which tends to zero as $F\nearrow\Gamma$.
For a monomial $(b\ot a)u_s$ apply first the left group estimate
and then the exact left coefficient identity. On the right, apply
first the coefficient estimate and then the exact group identity.

\smallskip
\noindent\emph{Step 3. Arbitrary elements of $N$.}
By (i), \eqref{eq:marginal} holds with $C=1$. We show that these bounds pass to $V_r\eta_h$ uniformly in
$r$. Write $\eta_h=f_hu_h$, where $f_h\in(L^2(R)\ot\cL)^\omega$.
For $a\in R$, \eqref{eq:marginal} gives
\[
 \|af_h\|_2=\|a\eta_h\|_2\leq\|a\|_2,\qquad
 \|f_ha\|_2=\|\eta_h(u_h^*au_h)\|_2\leq\|a\|_2.
\]
Put $S_r=\theta_r(R)\subset N_2$ and $f'_h=\theta_r(f_h)$, using
the amplified $L^2$-isometry induced by $\theta_r$. For $y\in N_2$,
let $a=\theta_r^{-1}(E_{S_r}(y^*y)^{1/2})$. Compressing left
multiplication by $y^*y$ to $L^2(S_r)$ in each component gives
\[
 \|yf'_h\|_2^2
 =\|E_{S_r}(y^*y)^{1/2}f'_h\|_2^2
 =\|af_h\|_2^2\leq\|a\|_2^2=\|y\|_2^2.
\]
Using $E_{S_r}(yy^*)$ on the right gives
$\|f'_hy\|_2\leq\|y\|_2$. Since $V_r\eta_h=f'_hu_h$, the same
two estimates hold for $V_r\eta_h$ (replace $y$ by $u_hyu_h^*$
on the right). Summing over $h\in F$ gives
\begin{equation}\label{eq:bound2}
 \|yV_r\eta\|_2,\ \|(V_r\eta)y\|_2
 \leq |F|\|y\|_2+\|y\|_\infty\|\eta-\eta_F\|_2.
\end{equation}
By \eqref{eq:bound} the same estimate holds for $\eta$ and $y\in N$.

Let $x\in N$. By Kaplansky density choose uniformly bounded finite
sums $x_j$ of the monomials in Step 2 converging to $x$ in $L^2$.
Applying these estimates to $x-x_j$, we get
\begin{align*}
 \|V_r(x\eta)-xV_r\eta\|_2
 &\leq\|V_r(x_j\eta)-x_jV_r\eta\|_2\\
 &\quad+2|F|\|x-x_j\|_2
       +2\|x-x_j\|_\infty\|\eta-\eta_F\|_2.
\end{align*}
The same estimate holds on the right. Letting successively
$r\to\infty$, $j\to\infty$ and $F\nearrow\Gamma$ proves \eqref{eq:bimod}.
\end{proof}

\subsection{Spectral gap on the doubled Bernoulli space}
\begin{thm}\label{thm:uniformVr}
Let $(\widehat\xi_n)_n$ be the sequence in \eqref{eq:label}.
\begin{enumerate}[\rm (a)]
\item For every free ultrafilter $\omega$ on $\N$, put
$\eta=\sum_{h\in\Gamma}(e_h\widehat\xi_n)_\omega$. Then
\begin{equation}\label{eq:convergenceVreta}
 \lim_{r\to\infty}\|V_r^\omega\eta-\eta\|_2
 =\lim_{r\to\infty}\|(1-Q_r^\omega)\eta\|_2=0.
\end{equation}
\item For every finite subset $F\subset\Gamma$, we have
\begin{equation}\label{eq:uniformVr}
 \lim_{r\to\infty}\sup_n
 \|V_r(e_F\widehat\xi_n)-e_F\widehat\xi_n\|_2=0.
\end{equation}
Equivalently, we have
\begin{equation}\label{eq:uniformQr}
 \lim_{r\to\infty}\sup_n
 \|(1-Q_r)e_F\widehat\xi_n\|_2=0.
\end{equation}
\end{enumerate}
\end{thm}

\begin{proof}
\emph{Proof of (a).} Put $\widehat\xi=(\widehat\xi_n)_\omega$.
By Lemma~\ref{lem:reiter}(ii) and Proposition~\ref{prop:length},
\[
 \|x\widehat\xi\|_2=\|\widehat\xi x\|_2=\|x\|_2\quad(x\in N),
 \qquad
 \|q_{>d}\widehat\xi\|_2\leq\sup_n\|q_{>d}\widehat\xi_n\|_2
 \xrightarrow[d\to\infty]{}0.
\]
Thus Lemma~\ref{lem:bimod} gives \eqref{eq:bimod} on $\eta=p\widehat\xi$.
Moreover, by \eqref{eq:fixed-vector-inputs} and Lemma~\ref{lem:normal},
$\widehat\pi(g)\eta=\eta$ for every $g\in\Gamma$.

Fix $g\in\Gamma$ and put $x=\Delta(u_g)$. Since $x\rho_g(\eta)=\eta x$
and $V_r$ commutes with $\rho_g$, \eqref{eq:bimod} gives
\begin{align*}
 \|\widehat\pi(g)V_r\eta-V_r\eta\|_2
 &=\|x\rho_g(V_r\eta)-(V_r\eta)x\|_2\\
 &\leq\|xV_r\eta-V_r(x\eta)\|_2
       +\|V_r(\eta x)-(V_r\eta)x\|_2\longrightarrow0.
\end{align*}
By Lemma~\ref{lem:coarse},
$L^2(N_2)\ominus L^2(N)\wc L^2(N)\ot_P L^2(N)$.
Put $E=E_N\ot\id$. By $N$-bimodularity of $E_N$, the projection $E$
commutes with $\widehat\pi(g)$ for every $g\in\Gamma$.
Applying Lemma~\ref{lem:gap} to $(1-E)\xi$ and passing to the
ultrapower, we obtain a finite set $K\subset\Gamma$ and $C>0$ such that
\begin{equation}\label{eq:secondgap}
 \|\xi-E\xi\|_2^2\leq C\sum_{g\in K}
 \|\widehat\pi(g)\xi-\xi\|_2^2\qquad(\xi\in\cK_2^\omega).
\end{equation}
Taking $\xi=V_r\eta$, we get $\|V_r\eta-EV_r\eta\|_2\to0$.
Lemma~\ref{lem:transversalityVr} now gives \eqref{eq:convergenceVreta}.

\smallskip

\noindent\emph{Proof of (b).} Fix a finite subset $F\subset\Gamma$. Since $e_Fp=e_F$ and
$e_F$ commutes with $Q_r$, \eqref{eq:convergenceVreta} gives
\begin{equation}\label{eq:ultraQr}
 \lim_{r\to\infty}\lim_{n\to\omega}
 \|(1-Q_r)e_F\widehat\xi_n\|_2
 =\lim_{r\to\infty}\|(1-Q_r)e_F\eta\|_2=0.
\end{equation}
Suppose \eqref{eq:uniformQr} fails. Since $Q_r\nearrow1$ strongly
on $\cK$, there are $\eps>0$ and strictly increasing $n_j$ such that
$\|(1-Q_j)e_F\widehat\xi_{n_j}\|_2\ge\eps$ for all $j$.
For any free ultrafilter containing $\{n_j:j\ge1\}$, monotonicity
gives $\lim_{n\to\omega}\|(1-Q_r)e_F\widehat\xi_n\|_2\ge\eps$
for every fixed $r$, contradicting \eqref{eq:ultraQr}.
This proves \eqref{eq:uniformQr}. The assertion \eqref{eq:uniformVr}
follows from Lemma~\ref{lem:transversalityVr} and \eqref{eq:compressionVr}.
\end{proof}

\section{Uniform convergence on \texorpdfstring{$\Delta(\rL(\Gamma))$}{the image of the group algebra}}\label{sec:transfer}

We use Notation~\ref{not:bernoulli}. Fix $P\in\{M\ot1,1\ot M\}$,
write $N=P\ovt M$ with $P$ first and put
$\tN=P\ovt\tM$. By Proposition~\ref{prop:length}, the vectors
$\widehat\xi_n$ of \eqref{eq:label} satisfy
\begin{equation}\label{eq:seq7}
 \delta_t:=\sup_n\|\widehat\alpha_t(\widehat\xi_n)-\widehat\xi_n\|_2
 \longrightarrow0\quad(t\to0).
\end{equation}
Our goal is to pass from \eqref{eq:seq7} to uniform convergence on
$(Q)_1$. Averaging Lemma~\ref{lem:slices} against $\mu_n$ gives decay
relative to $M\ot1$ and $1\ot M$. In order to pass to $M\ovt A$
and $A\ovt M$, we first apply Theorem~\ref{thm:uniformVr} and then
approximate the coefficients at the retained coordinates.

\subsection{Uniform approximation by finitely many Bernoulli coordinates}\label{subsec:coordinates}
By Theorem~\ref{thm:uniformVr}(b), for every finite $F\subset\Gamma$,
\begin{equation}\label{eq:spatial}
 \lim_{r\to\infty}\sup_n\|(1-Q_r)e_F\widehat\xi_n\|_2=0.
\end{equation}

\subsection{Finite-dimensional approximation of the Bernoulli base}\label{subsec:baseapprox}
Our goal is to prove that
\begin{equation}\label{eq:finiteFourierDecay}
 \lim_n\|e_F\widehat\xi_n\|_2=0
 \qquad(F\subset\Gamma\text{ finite}).
\end{equation}
This will give the decay of the conditional expectations in
Lemma~\ref{lem:decay7} by finite Fourier approximation.

For every $z\in N$, orthogonality in the last tensor factor gives
\[
 \|(E_P\ot\id)(z^*\widehat\xi_n)\|_2^2
 =\sum_{k\in\Gamma}\mu_n(k)\|E_P(z^*\Delta(u_k))\|_2^2
 \longrightarrow0
\]
by Lemma~\ref{lem:slices} and \eqref{eq:prob}.
If $A_0$ is finite-dimensional, expanding in a basis of $L^2(A_{B_r})$
gives $\|Q_re_F\widehat\xi_n\|_2\to0$ for fixed $r,F$ by a finite
sum of these estimates. In particular, by \eqref{eq:compressionVr}
and the norm convergence of the series defining $\eta$, we obtain
\begin{equation}\label{eq:finiteorth}
 (E_N\ot\id)^\omega V_r^\omega\eta
 =\sum_{h\in\Gamma}(Q_re_h\widehat\xi_n)_\omega=0
 \qquad(r\geq1).
\end{equation}
Combining $\|Q_re_F\widehat\xi_n\|_2\to0$ with \eqref{eq:spatial} gives
\eqref{eq:finiteFourierDecay}. For a general base even one coordinate
can support an infinite orthonormal sequence, and termwise decay no
longer suffices. We therefore seek projections $J_m$ commuting
with $Q_r$ and $e_F$ such that
\begin{equation}\label{eq:internalGoal}
 \lim_{m\to\infty}\sup_n\|(1-J_m)\widehat\xi_n\|_2=0
\end{equation}
and such that $Q_rJ_m$ acts on each Fourier coefficient by
$E_{P\ovt D_{r,m}}$ for a finite-dimensional algebra $D_{r,m}$,
possibly in a larger Bernoulli algebra. Indeed,
\[
 \|(1-Q_rJ_m)e_F\widehat\xi_n\|_2
 \le\|(1-Q_r)e_F\widehat\xi_n\|_2+\|(1-J_m)\widehat\xi_n\|_2.
\]
Together, \eqref{eq:spatial} and \eqref{eq:internalGoal} will thus
reduce the proof to a finite sum (Lemma~\ref{lem:decay7}).

For an infinite-dimensional base, realize $A_0$ inside
\[
 D_0=\overline{\bigotimes}_{j\ge1}(\C^2,\tau_{1/2}),
 \qquad \tau_{1/2}(a,b)=(a+b)/2.
\]
Indeed, every standard probability space is a factor of the diffuse
fair coin product space. If the base is diffuse we may take $A_0=D_0$.
Write $D_0=C_m\ovt T_m$ for the splitting into the first $m$ factors
and the remaining tail. Here $i\in\Gamma$ indexes the Bernoulli coordinates,
while $j\ge1$ indexes the tensor factors within each copy of $D_0$.
For uniform notation in the finite-dimensional case take $D_0=C_m=A_0$ and $T_m=\C$.

Put $D=D_0^{\ovt\Gamma}$, $M_D=D\rtimes\Gamma$ and
\[
 N_D=P\ovt M_D,\qquad
 N_{D,2}=P\ovt\big((D\ovt D)\rtimes\Gamma\big).
\]
The action on $D\ovt D$ is diagonal. We identify $N\subset N_D$
via the coordinatewise embedding and $N_D\subset N_{D,2}$ via
the first copy of $D$. Both inclusions preserve the group unitaries.
We keep the same unitaries $\Delta(u_g)\in N$ and vectors $\widehat\xi_n$.
Neither $\Delta$ nor $\alpha_t$ needs to be extended.
We continue to write $e_F$ for the Fourier projections and $Q_r$
for the projection acting coefficientwise by $E_{P\ovt D_{B_r}}$.
These restrict to the original projections on $L^2(N)$, since both
expectations onto the ball integrate out exactly the coordinates outside it.

At each coordinate use the trace-preserving homomorphism
\[
 \varphi_m:D_0\to D_0\ovt D_0,\qquad
 \varphi_m(ab)=a\ot b\quad(a\in C_m,\ b\in T_m).
\]
Since $\varphi_m^{\ot\Gamma}$ commutes with the shift, we obtain a
trace-preserving $*$-homomorphism $\Theta_m:N_D\to N_{D,2}$ fixing
$P$ and all $u_h$. On each local tensor with entries in
$\bigcup_j C_j$ this map eventually agrees with the inclusion.
By density, $\|\Theta_m(x)-x\|_2\to0$ for every $x\in N_D$.

Let $J_m$ act on each Fourier coefficient by $E_{P\ovt C_m^{\ovt\Gamma}}$,
leaving the labels unchanged. On each Fourier coefficient, $Q_r$ and
$J_m$ thus act by the conditional expectations onto $P\ovt D_{B_r}$
and $P\ovt C_m^{\ovt\Gamma}$, respectively. Since these conditional
expectations commute, we have $Q_rJ_m=J_mQ_r$. Moreover, $Q_rJ_m$
acts on each Fourier coefficient by $E_{P\ovt D_{r,m}}$,
where
\[
 D_{r,m}=\overline{\bigotimes}_{i\in B_r}C_m,\qquad
 \dim D_{r,m}=(\dim C_m)^{|B_r|}<\infty.
\]
Both projections commute with $e_F$. It remains to prove
\eqref{eq:internalGoal}.

\begin{lem}\label{lem:internal}
We have
\[
 \lim_m\sup_n\|\Theta_m(\widehat\xi_n)-\widehat\xi_n\|_2=0,
 \qquad
 \lim_m\sup_n\|(1-J_m)\widehat\xi_n\|_2=0.
\]
\end{lem}
\begin{proof}
Let $e$ denote the projection onto the amplified $L^2(N_D)$.
Since $e\Theta_m=J_m$ by the formula on each coordinate, we have
\[
 \|\Theta_m\xi-\xi\|_2^2
 =2\|(1-e)\Theta_m\xi\|_2^2=2\|(1-J_m)\xi\|_2^2.
\]
By Lemma~\ref{lem:coarse},
$L^2(N_{D,2})\ominus L^2(N_D)\wc L^2(N_D)\ot_P L^2(N_D)$.
Restricted to $N$, the right side embeds into an amplification of
$\cK_P=L^2(N)\ot_P L^2(N)$. Indeed, it is $L^2(P)$ tensored with
the coarse $M_D$-correspondence, and each normal action of $M$ on
$L^2(M_D)$ embeds into an amplification of the standard action.

Thus, as an $N$-bimodule,
$\cH:=L^2(N_{D,2})\ominus L^2(N_D)\wc\cK_P$.
By Lemma~\ref{lem:gap}, there exist a finite set $K\subset\Gamma$
and $C>0$ such that
\begin{equation}\label{eq:internalGap}
 \|\eta\|_2^2\le C\sum_{g\in K}\|\widehat\pi(g)\eta-\eta\|_2^2
 \qquad(\eta\in\cH\ot\ell^2(\Gamma)).
\end{equation}

Put $\zeta_{m,n}=\Theta_m(\widehat\xi_n)$. By multiplicativity,
the coefficients $\Theta_m(\Delta(u_k))$ are unitaries. Hence
$\|x\zeta_{m,n}\|_2=\|\zeta_{m,n}x\|_2=\|x\|_2$ for $x\in N_{D,2}$.
Inserting $\Theta_m(\Delta(u_g))$ on both sides as in
Proposition~\ref{prop:length}, we obtain
\[
 \|\widehat\pi(g)\zeta_{m,n}-\zeta_{m,n}\|_2
 \le 2\|\Theta_m(\Delta(u_g))-\Delta(u_g)\|_2+
 \|\widehat\pi(g)\widehat\xi_n-\widehat\xi_n\|_2.
\]
We apply \eqref{eq:internalGap} to
$\eta_{m,n}=(1-e)\zeta_{m,n}\in\cH\ot\ell^2(\Gamma)$.
Since $\Delta(u_g)\in N_D$, the projection $e$ commutes with
$\widehat\pi(g)$. Hence
\begin{align*}
 \|(1-e)\zeta_{m,n}\|_2^2
 &\le C\sum_{g\in K}\|\widehat\pi(g)\eta_{m,n}-\eta_{m,n}\|_2^2\\
 &\le C\sum_{g\in K}\|\widehat\pi(g)\zeta_{m,n}-\zeta_{m,n}\|_2^2.
\end{align*}
For fixed $m$, the commutator estimate and Lemma~\ref{lem:reiter}(i) give
\[
 \limsup_n\|(1-e)\zeta_{m,n}\|_2^2
 \le 4C\sum_{g\in K}\|\Theta_m(\Delta(u_g))-\Delta(u_g)\|_2^2\xrightarrow[m\to\infty]{}0.
\]
The identity above gives $\lim_m\limsup_n\|(1-J_m)\widehat\xi_n\|_2=0$.
Since $J_m\nearrow1$ strongly, increasing $m$ handles the finitely
many remaining vectors without increasing any of the other errors.
\end{proof}

\subsection{Decay of the conditional expectations}
\begin{lem}\label{lem:decay7}
For all $x,y\in N$ and $R=M\ovt A$ or $A\ovt M$, we have
\[
 \lim_n\|(E_R\ot\id)(x\widehat\xi_n y)\|_2=0.
\]
Moreover, $\|e_F\widehat\xi_n\|_2\to0$ for every finite
$F\subset\Gamma$ for the Fourier expansion in the first or the second copy of $M$, and
\[
 Q\nprec_N M\ovt A \qquad\text{and}\qquad Q\nprec_N A\ovt M.
\]
\end{lem}
\begin{proof}
Fix $P\in\{M\ot1,1\ot M\}$ and write $N=P\ovt M$ with $P$ first.
Let $F\subset\Gamma$ be finite and $\eps>0$. By \eqref{eq:spatial}
and Lemma~\ref{lem:internal}, choose $r,m$ such that
\[
 \sup_n\|(1-Q_rJ_m)e_F\widehat\xi_n\|_2<\eps.
\]
For a finite-dimensional base we take $J_m=1$.
Let $a_1,\ldots,a_d$ be an orthonormal basis of $L^2(D_{r,m})$
and put $z_{j,h}=1\ot a_ju_h\in N_D$. Since $\widehat\xi_n$ has
coefficients in $N$, the tower property and $N$-bimodularity of $E_N$
give
\[
 \|Q_rJ_me_F\widehat\xi_n\|_2^2
 =\sum_{h\in F}\sum_{j=1}^d
 \|(E_P\ot\id)(E_N(z_{j,h}^*)\widehat\xi_n)\|_2^2
 \longrightarrow0.
\]
Indeed, each term tends to zero by Lemma~\ref{lem:slices} and
\eqref{eq:prob}, as above. Hence
$\limsup_n\|e_F\widehat\xi_n\|_2\le\eps$. This proves
\eqref{eq:finiteFourierDecay}.

Let $x,y\in N$ have finite Fourier supports $S,T$
in the last factor. Only indices in $S^{-1}T^{-1}$ can contribute
to the identity coefficient of $x\widehat\xi_n y$. Hence
\[
 \|(E_{P\ovt A}\ot\id)(x\widehat\xi_n y)\|_2
 \le\|x\|_\infty\|y\|_\infty
 \|e_{S^{-1}T^{-1}}\widehat\xi_n\|_2\longrightarrow0.
\]
The general case follows by bounded $L^2$-approximation, using
Lemma~\ref{lem:reiter}. Interchanging the factors gives the other estimate.

Finally, put $\cR=\{M\ovt A,A\ovt M\}$. By orthogonality of the
labels, for every finite $\cF\subset N_1$ we have
\[
 \lim_n\sum_{k\in\Gamma}\mu_n(k)
 \sum_{R\in\cR}\sum_{x,y\in\cF}\|E_R(x\Delta(u_k) y)\|_2^2=0.
\]
Choose increasing finite sets $\cF_j$ with $\|\cdot\|_2$-dense
union in $N_1$. Since each $\mu_n$ is a probability, we can choose
$k_j\in\Gamma$ for which the inner double sum with $\cF=\cF_j$
is less than $1/j$. Thus $\|E_R(x\Delta(u_{k_j})y)\|_2\to0$ for all
$x,y\in N$ and both $R\in\cR$. Apply Theorem~\ref{corner} to
the subgroup $\{\Delta(u_g):g\in\Gamma\}$ generating $Q$.
\end{proof}

\subsection{The mixing argument}
We adapt the argument of \cite[Section~8.1, Claim~2]{Dr23} in the
proof of Theorem~E, following the earlier argument of Ioana and Tucker-Drob
\cite[proof of Theorem~11, Claim~5.12]{TD20}. The point is that
the Fourier index of $\Delta(u_k)$ in the deformed factor can differ
from $k$. Lemma~\ref{lem:decay7} controls precisely this index.

\begin{lem}\label{lem:orth}
For every $g\in\Gamma$ and $v,w\in\tN\ominus N$,
\[
 \lim_n\langle v\rho_g\widehat\xi_n,\widehat\xi_n w\rangle=0.
\]
\end{lem}
\begin{proof}
By orthogonality of the labels and unitarity of $\Delta(u_k)$,
$\|v\rho_g\widehat\xi_n\|_2=\|v\|_2$ and
$\|\widehat\xi_n w\|_2=\|w\|_2$. Thus it suffices by density to
take $v=a u_s$ and $w=b u_t$ with bounded coefficients in
$L^2(P)\ot\cD_J$ and $L^2(P)\ot\cD_I$, respectively, for nonempty
finite $I,J\subset\Gamma$ as in Section~\ref{sec:prelim}.

In $v\rho_g\widehat\xi_n$ the set of Bernoulli coordinates with entries orthogonal to $L^2(A_0)$ is $J$,
since $\cD_J$ is an $A$-bimodule and $\rho_g$ permutes only the labels.
In $(e_h\widehat\xi_n)w$ the corresponding set is $hI$, since $u_h b=\sigma_h(b)u_h$
with the shift acting trivially on $P$. The two terms are orthogonal
unless $hI=J$. For any $i\in I$, the set $F=\{h:hI=J\}$ is contained
in $Ji^{-1}$ and hence finite. It follows that
\[
 |\langle v\rho_g\widehat\xi_n,\widehat\xi_n w\rangle|
 \le\|v\|_2\,\|e_F\widehat\xi_n\|_2\,\|w\|_\infty\longrightarrow0
\]
by Lemma~\ref{lem:decay7}.
\end{proof}

\begin{prop}\label{prop:transfer}
Let $\alpha_t$ be the Bernoulli deformation on the first or the second
tensor factor of $N=M\ovt M$, acting trivially on the other factor.
With $\delta_t$ as in \eqref{eq:seq7}, we have
\[
 \sup_{x\in (Q)_1}\|\alpha_t(x)-x\|_2\le4\delta_t.
\]
In particular, the deformation converges uniformly on $(Q)_1$.
\end{prop}
\begin{proof}
Fix $t$ and $g\in\Gamma$. Put
$a=\alpha_t(\Delta(u_g))$ and $v=a-E_N(a)$. Applying $\widehat\alpha_t$
to $\widehat\pi(g)\widehat\xi_n-\widehat\xi_n\to0$ and using
\eqref{eq:seq7}, we obtain
\[
 \limsup_n\|a\rho_g\widehat\xi_n-\widehat\xi_n a\|_2\le2\delta_t.
\]
Projecting onto $(L^2(\tN)\ominus L^2(N))\ot\ell^2(\Gamma)$
replaces $a$ by $v$. By Lemma~\ref{lem:orth} the cross term tends
to zero, so
\[
 2\|v\|_2^2=\lim_n\|v\rho_g\widehat\xi_n-\widehat\xi_n v\|_2^2
 \le4\delta_t^2.
\]
By \eqref{eq:trans}, $\|\alpha_t(\Delta(u_g))-\Delta(u_g)\|_2\le2\delta_t$.
Crucially, the bound is independent of $g$.

Let $z_t$ be the element of minimal $L^2$-norm in the closed convex
hull of $\{\Delta(u_g)\alpha_t(\Delta(u_g))^*:g\in\Gamma\}$ in $L^2(\tN)$.
It belongs to the unit ball of $\tN$ and
$\norm{z_t-1}\le 2\delta_t$. Uniqueness gives
$\Delta(u_g)z_t=z_t\alpha_t(\Delta(u_g))$, hence $xz_t=z_t\alpha_t(x)$ for every
$x\in Q$ by normality. Thus for $x\in (Q)_1$,
\[
 \norm{\alpha_t(x)-x}\le
 \norm{(1-z_t)\alpha_t(x)}+\norm{x(z_t-1)}
 \le4\delta_t.
\]
\end{proof}

\begin{rem}[The property Gamma case]\label{rem:gamma}
Suppose $L=\LG$ has property Gamma. By \cite[Theorem~3.1]{HU},
take decreasing diffuse abelian subalgebras $A_n\subset L$ with $L_n=A_n'\cap L\nearrow L$. Since $L$ is
non-amenable, some $L_k$ has a nonzero central projection $p$ such
that $pL_k$ has no amenable direct summand. Put $q=\Delta(p)$ and
$Q_n=\Delta(pL_np)$ for $n\ge k$.

Fix $P\in\{M\ot1,1\ot M\}$ and write $N=P\ovt M$ with $P$ first.
By \cite[Lemma~10.2(5)]{IPV13}, $Q_k$ is strongly non-amenable
relative to $P$. For $n\ge k$, $D_n=\Delta(A_np)$ commutes with
$Q_n\supset Q_k$. Moreover, $D_n\nprec_N P$ by
\cite[Lemma~10.2(1),(2)]{IPV13}. Indeed, $A_np$ is diffuse and
$A_np\prec_M B$ would imply $B\prec_M (A_np)'\cap pMp\subset L$
by passing to commutants and using mixing of $L\subset M$,
contrary to the proof of Lemma~\ref{lem:mixing}.
Since $Q_k$ lies in the relative commutant of $D_n$ in $qNq$, this commutant is strongly non-amenable relative to $P$. The quasi-normalizer algebra of $D_n$ contains $Q_n$,
so it does not embed into $P\ovt A$ by \cite[Lemma~10.2(5)]{IPV13}.

By the spectral gap criterion \cite[Corollary~4.3]{IPV13} applied to
$D_n$, a partial isometry with range projection $q$ conjugates $Q_n$
into $P\ovt L$. Hence $Q_n$ is $\alpha$-rigid, since $\alpha_t$
fixes $P\ovt L$ pointwise. Also $Q_k'\cap q\tN q\subset qNq$ by
Lemma~\ref{lem:coarse} and strong relative non-amenability of $Q_k$.
Thus the rigid envelope of $Q_k$ contains every $Q_n$ by
\cite[Corollary~3.7(i)]{dSHHS}. Consequently
$\bigvee_{n\ge k}Q_n=qQq$ is $\alpha$-rigid, and so is $Q$ by
\cite[Proposition~5.6]{dSHHS}, since $Q$ is a factor.
Finally $Q\nprec_N P\ovt A$ by \cite[Lemma~10.2(5)]{IPV13}.
The localization and reconstruction arguments in the next section
now give the conclusion.
\end{rem}

\section{Localization of the comultiplication and proof of Theorem~\ref{main:A}}
With $L=\LG$ and $Q=\Delta(L)$ as in Notation~\ref{not:bernoulli},
we combine Lemma~\ref{lem:decay7} and Proposition~\ref{prop:transfer}
with the localization theorem of \cite[Theorem~4.2]{IPV13}.
\begin{lem}\label{lem:local}
There is a unitary $w\in N$ such that $wQw^*\subset L\ovt L$.
\end{lem}

\begin{proof}
We follow Step~1 in the proof of \cite[Theorem~8.2]{IPV13}.
By Lemma~\ref{lem:decay7} and Proposition~\ref{prop:transfer},
\[
 Q\nprec_N M\ovt A,\qquad
 \lim_{t\to0}\sup_{x\in Q_1}
 \|(\id\ot\alpha_t)(x)-x\|_2=0.
\]
For every nonzero projection $p\in Q'\cap N$, this convergence is
uniform on $(Qp)_1=Q_1p$. Thus Lemma~\ref{lem:multiplier} gives
\cite[(4.6)]{IPV13} with $\rho=\rho_t$ and $\delta=\tau(p)/2$
for $t>0$ sufficiently small. Since the point stabilizers are trivial,
\cite[Theorem~4.2]{IPV13} and the maximality argument in the proof
of \cite[Corollary~4.3]{IPV13} yield a unitary $w_1\in N$ such that
$w_1Qw_1^*\subset M\ovt L$.

By Lemma~\ref{lem:decay7}, $Q\nprec_N A\ovt M$, hence
$w_1Qw_1^*\nprec_{M\ovt L} A\ovt L$. Moreover,
$\alpha_t\ot\id$ converges uniformly on $(w_1Qw_1^*)_1$ by
Proposition~\ref{prop:transfer} and pointwise convergence on $w_1$.
Repeating the argument in the first factor gives a unitary
$w_2\in M\ovt L$ such that $w_2w_1Qw_1^*w_2^*\subset L\ovt L$.
Thus $w=w_2w_1$ works.
\end{proof}

\begin{proof}[Proof of Theorem~\ref{main:A}]
By Lemma~\ref{lem:local}, there exists a unitary $w\in M\ovt M$ such that
\[
 w\Delta(\LG)w^*\subset\LG\ovt\LG.
\]
Since $\Gamma$ is non-amenable and inner amenable, the Bernoulli action
$\Gamma\car X$ is $\cU_{\fin}$-cocycle superrigid by
\cite[Theorem~11 and Corollary~12]{TD20} and \cite[Lemma~2.11]{Pop07}.
The conclusion now follows from
\cite[proof of Theorem~10.1]{IPV13}, as explained in
\cite[proof of Theorem~8.2]{HHI23}.
\end{proof}

\section{Proof of Theorem~\ref{main:B}}\label{sec:wreath}

Put $D_0=\rL(A)$, $D=D_0^{\ovt B}$ and identify
$M=D\rtimes B=\rL(\Lambda)$. Since $B$ is infinite and $A$ is
non-trivial, $A\wr B$ is icc, so this identification preserves traces.
Moreover, $\Lambda$ is non-amenable since $\rL(B)\subset M$.

Suppose that $\Lambda$ is inner amenable. Let $\Delta:M\to N=M\ovt M$
be given by $\Delta(v_s)=v_s\ot v_s$ for the canonical unitaries of
$\Lambda$. Choose probabilities $\mu_n$ on $\Lambda$ as in
\eqref{eq:prob} and put
\[
 \widehat\xi_n=\sum_{s\in\Lambda}\sqrt{\mu_n(s)}\,\Delta(v_s)\ot v_s.
\]
We apply the argument of Sections~\ref{sec:gap}--\ref{sec:transfer}
with $P=M\ot1$ and $Q=\Delta(M)$. Here $\Lambda$ indexes the
labels and $B$ indexes the Bernoulli coordinates
and Fourier expansion in the second factor. We verify the inputs.

First, Lemma~\ref{lem:reiter} holds verbatim with $v_s$ in place
of $u_s$. The spectral gap in Lemma~\ref{lem:gap} follows directly
since
\[
 L^2(N)\ot_P L^2(N)\cong L^2(M)\ot L^2(M)\ot L^2(M),
\]
where conjugation by $\Delta(v_g)$ acts on the canonical basis by
$(s,t,r)\mapsto(gsg^{-1},gt,rg^{-1})$. This action is free, so its
representation is a multiple of $\lambda_\Lambda$, also after tensoring
with the conjugation representation on the labels. Since $D_0$ is
amenable, Lemma~\ref{lem:coarse} applies. Thus the proof of
Proposition~\ref{prop:length} gives
$\sup_n\|(\id\ot\alpha_t\ot\id)(\widehat\xi_n)-\widehat\xi_n\|_2\to0$
and hence the length bound in Lemma~\ref{lem:bimod}(ii).
Part (i) follows from the tracial identities of Lemma~\ref{lem:reiter}(ii).
Projecting onto the fixed $B$-Fourier summands, Lemma~\ref{lem:normal}
gives invariance of $p\widehat\xi$ under the amplified representation
of $\Lambda$. The proof of Theorem~\ref{thm:uniformVr}
therefore applies with
$B$ indexing the Fourier summands and the Bernoulli coordinates,
and $\Ad(\Delta(v_g))\ot\rho_g$ acting for $g\in\Lambda$ on
$L^2(N)\ot\ell^2(\Lambda)$ and its doubled extension.

Next, the one-sided estimate needed from Lemma~\ref{lem:slices} is immediate since
\[
 E_P((x\ot y)\Delta(v_s))=\tau(yv_s)xv_s\ot1
 \longrightarrow0\quad\text{in }L^2\quad(s\to\infty)
\]
for $x,y\in M$, and finite sums of elementary tensors are
$L^2$-dense. For Lemma~\ref{lem:internal}, embed $D_0$ into
$\rL(A\wr\Z)\cong\overline{\bigotimes}_{j\ge1}\rM_2(\C)$,
using that $A\wr\Z$ is amenable and icc \cite{Con76}.
The proof is unchanged with matrix factors in place of $\C^2$,
since the first $m$ tensor factors commute with the tail.
The proofs of Lemma~\ref{lem:decay7} and Proposition~\ref{prop:transfer}
therefore give, for every finite $F\subset B$,
\[
 \|e_F\widehat\xi_n\|_2\longrightarrow0,\qquad
 \lim_{t\to0}\sup_{x\in\Delta(M)_1}
 \|(\id\ot\alpha_t)(x)-x\|_2=0.
\]

Since $\Delta(v_s)=v_s\ot v_s$, we get
$\sup_{s\in\Lambda}\|\alpha_t(v_s)-v_s\|_2\to0$.
The convexity argument at the end of Proposition~\ref{prop:transfer}
gives uniform convergence on $M_1$. This contradicts
Lemma~\ref{lem:multiplier}. Indeed, if $x_d$ is the product of copies
of a trace-zero group unitary in $D_0$ at $d$ distinct coordinates,
then for fixed sufficiently small $t\ne0$ we have
$\|\alpha_t(x_d)-x_d\|_2^2=2(1-\rho_t^d)\to2$ as $d\to\infty$.
\qed

\begingroup
\hypersetup{urlcolor=black}

\endgroup
\end{document}